\documentclass[11pt]{article}
\usepackage{color}
\usepackage[normalem]{ulem}
\usepackage{tikz}
\usepackage{todonotes}
\usepackage{epsfig,enumerate,float,amsmath,amsfonts,amsbsy,amssymb,amsthm,mathrsfs,lineno,ifpdf,relsize,float,etoolbox}
\usepackage{xcolor}
\usepackage[colorlinks=true, allcolors=blue]{hyperref}
\usepackage[ruled,vlined,linesnumbered,procnumbered]{algorithm2e}
\usepackage[mathscr]{euscript}
\usepackage{graphicx}
\usepackage{setspace}
\usepackage{makecell}
\usepackage[utf8]{inputenc}
\usepackage[english]{babel}
\usepackage[numbers]{natbib}
\usepackage[usenames,dvipsnames]{pstricks}
\usepackage{pst-grad}
\usepackage{float}
\usepackage{tikz}
\usetikzlibrary{positioning,fit,backgrounds,arrows.meta}
\theoremstyle{plain}
\newtheorem{theorem}{Theorem}
\newtheorem{lemma}{Lemma}

\newtheorem{claim}{Claim}

\makeatletter
\AtBeginEnvironment{procedure}{\let\c@algocf\c@procedure}
\makeatother

\let\oldenumerate\enumerate
\renewcommand{\enumerate}{
	\oldenumerate
	\setlength{\itemsep}{1.5pt}
	\setlength{\parskip}{0pt}
	\setlength{\parsep}{0pt}
}
\title{Improper odd $6$-colorings of IC-planar graphs}
\author{$^1$Dinabandhu Pradhan, $^1$Vaishali Sharma, \\ \\
	$^{1}$Department of Mathematics \& Computing\\ Indian Institute of Technology (ISM), Dhanbad\\
	\small \tt Email: dina@iitism.ac.in; vaishali.sharma7791@gmail.com}

\begin{document}
	
		\maketitle
		
		\begin{abstract}
            An improper odd \(k\)-coloring of a graph is a vertex coloring with at most \(k\) colors, not necessarily proper, in which every non-isolated vertex has a color appearing an odd number of times in its open neighborhood. A graph is IC-planar if it admits a drawing in the plane such that each edge is crossed at most once and each vertex is incident with at most one crossed edge. We improve the best-known upper bound on the improper odd chromatic number of IC-planar graphs from eight to six. We also give an IC-planar graph that admits no improper odd 5-coloring, showing that the bound of six is best possible.
		\end{abstract}
		

\section{Introduction}

All graphs considered in this paper are finite, simple, and undirected.
We follow Bondy and Murty~\cite{BondyMurty2008} for notation and
terminology not defined here. A $k$-coloring of $G$ is a mapping
$c:V(G)\to[k]$, where $[k]=\{1,2,\ldots,k\}$. A coloring is
\emph{proper} if adjacent vertices receive distinct colors. An
\emph{odd $k$-coloring} is a proper $k$-coloring such that every
non-isolated vertex has a color appearing an odd number of times in its
open neighborhood. The minimum number of colors in an odd coloring of
$G$ is its \emph{odd chromatic number}, denoted by $\chi_o(G)$.
Petru\v{s}evski and \v{S}krekovski~\cite{PetrusevskiSkrekovski2022}
introduced odd coloring in 2022. They proved that every planar graph
admits an odd 9-coloring and conjectured that five colors suffice.

Cheilaris, Keszegh, and
P\'alv\"olgyi~\cite{CheilarisKeszeghPalvolgyi2013} introduced an
\emph{odd coloring} of a hypergraph as a coloring of its vertices such
that every hyperedge contains a color appearing an odd number of times.
For a graph $G$, define its \emph{open-neighborhood hypergraph} by $\mathcal{H}_{\mathrm{ON}}(G)
=\bigl(V(G),\{N_G(v):v\in V(G),\ d_G(v)>0\}\bigr)$.

An odd coloring of $\mathcal{H}_{\mathrm{ON}}(G)$ is equivalent to a
vertex coloring of $G$, not necessarily proper, in which every
non-isolated vertex has a color appearing an odd number of times in its
open neighborhood. Such a coloring is called an \emph{improper odd
coloring} of $G$. It is an \emph{improper odd $k$-coloring} if it uses
at most $k$ colors. The \emph{improper odd chromatic number} of $G$,
denoted by $\chi_{\mathrm{io}}(G)$, is the minimum number of colors in
an improper odd coloring of $G$. Clearly,
$\chi_{\mathrm{io}}(G)\leq\chi_o(G)$. For general graph classes,
Davies et al.~\cite{DaviesEtAl2025}
proved that every class with linear neighborhood complexity has bounded
improper odd chromatic number.

A related notion is \emph{open-neighborhood conflict-free coloring}.
Here, every vertex receives a color, and every non-isolated vertex has
a color appearing exactly once in its open neighborhood; adjacent
vertices are allowed to receive the same color. Note that every open-neighborhood conflict-free coloring is an improper odd coloring. Hlin\v{e}n\'y and M\'alik~\cite{HlinenyMalik2026} proved that every planar graph admits an open-neighborhood conflict-free coloring with at most four colors. It follows that every planar graph admits an improper odd 4-coloring.

In this paper, we consider improper odd colorings of IC-planar graphs.
A graph is \emph{IC-planar} if it admits a drawing in the plane in
which each edge is crossed at most once and each vertex is incident
with at most one crossed edge. 

Pan et al.~\cite{PanWangLiu2023} proved that every IC-planar
graph admits an odd 10-coloring. For improper odd coloring, Chen and
Zhang~\cite{ChenZhang2024} proved that nine colors suffice for every
IC-planar graph. Subsequently, Zhang et al.~\cite{ZhangMiaoLi2025} improved this upper bound to eight.
We improve the bound from eight to six. Our main result is the following.

\begin{theorem}\label{thm}
Every IC-planar graph admits an improper odd 6-coloring.
\end{theorem}

Note that $\chi_{\text{io}}(G)=6$. Since $G$ is IC-planar, $6$ is the tight bound on the improper odd chromatic number of IC-planar graphs. 

    \begin{figure}[h]
        \begin{center}
            \includegraphics[width=0.4\linewidth]{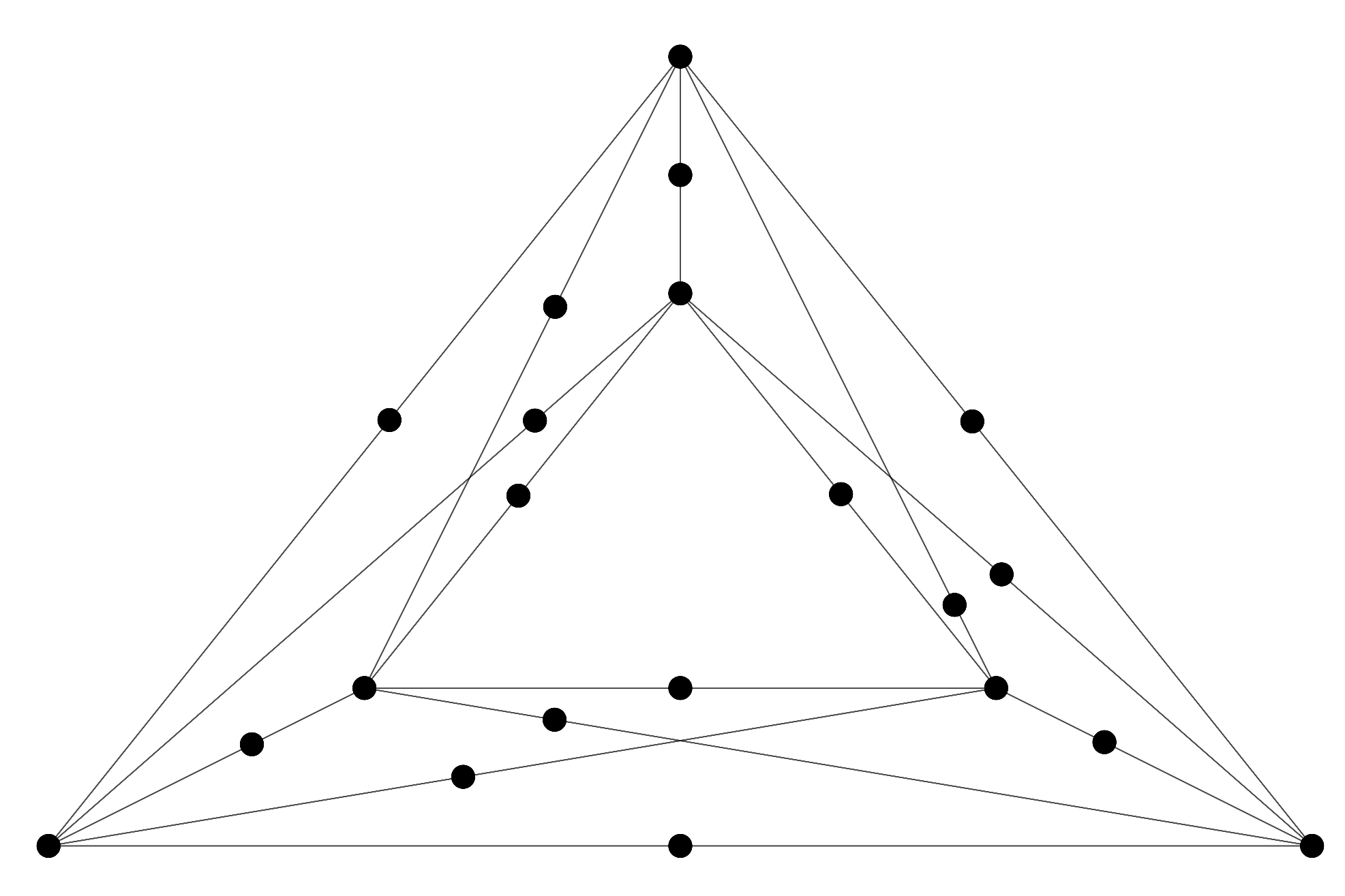}
        \end{center}
		\caption{An IC-planar drawing of the graph $S(K_6)$ obtained by subdividing each edge of $K_6$.}
		\label{S(K_6)}	
	\end{figure}

\section{Improper odd coloring of IC-planar graphs}\label{IC}

In this section we show that every IC-planar graph is improper odd $6$-colorable. Before getting into the proof, we give some definitions and present some results that we will use in our proof.
A graph $G$ is called a \emph{$1$-planar graph} if there exists a drawing of $G$ such that every edge of $G$ is crossed at most once. A graph with a specified
IC-planar drawing is called an \emph{IC-plane graph}. A \emph{kite} is a drawing of $K_4$ with an uncrossed quadrilateral boundary and two crossing diagonals. It is \emph{empty} if its interior contains no additional vertices. A partial coloring of $G$ is a mapping $c:T\to[k]$ for some $T\subseteq V(G)$. The coloring need not be proper. An odd color
of a vertex $v$ is a color appearing an odd number of times
among the vertices of $N_G(v)\cap T$. Whenever such a color
exists, we fix one of them. 

The following results will be used in the proof of
Theorem~\ref{thm}.

\begin{theorem}[Borodin~\cite{Borodin1995}]\label{thm:borodin}
Every 1-planar graph admits a proper coloring with at most six colors.
\end{theorem}

\begin{lemma}[{Brandenburg et al.~\cite{Brandenburg2016}}]\label{lem:augmentation}
Let $G = (V, E)$ be an IC-plane graph with $n$ vertices. There exists an $O(n)$-time algorithm that computes a plane-maximal IC-plane graph $G^+ = (V, E^+)$ with $E \subseteq E^+$ such that the following conditions hold:
\begin{enumerate}
    \item[(c1)] The four endpoints of each pair of crossing edges induce a kite.
    \item[(c2)] Each kite is empty.
    \item[(c3)] Let $C$ be the set of crossing edges in $G^+$. Let $C^* \subset C$ be a subset containing exactly one edge for each pair of crossing edges. Then $G^+ \setminus C^*$ is plane and triangulated.
    \item[(c4)] The outer face of $G^+$ is a 3-cycle of non-crossed edges.
\end{enumerate}
\end{lemma}

First, we prove a structural lemma for IC-planar graphs.

\begin{lemma}\label{lem:structure_IC_planar}
Every IC-planar graph $H$ with $\delta(H)\ge6$ contains two adjacent vertices $x$ and $y$ such that $d_H(x)=d_H(y)=6$ and $|N_H(x)\cap N_H(y)|\ge3$.
\end{lemma}

\begin{proof}
Fix an IC-planar drawing of $H$. We construct an augmented graph $H^+$ by applying Lemma~\ref{lem:augmentation}. We obtain $H^+$ with $V(H^+)=V(H)$ and $E(H)\subseteq E(H^+)$. Since $E(H)\subseteq E(H^+)$, we have $d_{H^+}(v)\ge d_H(v)\ge6$ for each $v$. By Lemma~\ref{lem:augmentation}, the endpoints of each pair of crossing edges induce a kite.  Let $t$ be the number of crossings in $H^+$. We construct a plane graph by deleting both crossing edges of each kite, and call the resulting plane graph $P$. Note that $V(P)=V(H^+)=V(H)$.  Since the endpoints of each deleted
diagonal remain joined along the boundary of its kite, $P$ is
connected. Since deleting exactly one edge per crossing results in a plane triangulation by Lemma~\ref{lem:augmentation}, each kite produces one quadrilateral face in $P$. Moreover, all other faces remain 
$3$-faces. Since $H^+$ is an IC-planar graph, each vertex of $H^+$ is incident to at most one crossing edge. Note that each vertex of a kite is incident to a crossing inside. Therefore, distinct kites have disjoint vertex sets. Thus, the $t$ quadrilateral faces of $P$ are pairwise vertex-disjoint. Since the endpoints of every deleted diagonal have a path between them along the boundary, $P$ is connected. 
Note that the degree of each corner vertex of each quadrilateral face in $P$ is exactly one less than that in $H^+$. Hence,

 $$d_P(v)=
 \begin{cases}
 d_{H^+}(v)-1,&\text{if $v$ is a kite corner},\\
 d_{H^+}(v),&\text{otherwise}.
 \end{cases}$$
 
In particular, $d_P(v)\ge5$ for each $v\in V(P)$, and every vertex with degree five of $P$ belongs to exactly one quadrilateral and has degree six in $H^+$.

\begin{claim}\label{sub_struct}
    At least one quadrilateral face of $P$ is incident to at least three $5$-vertices.
\end{claim}
\begin{proof}
    For the sake of contradiction, assume that each quadrilateral is incident to at most two $5$-vertices.
    We assign initial charge $\mu(v)=d_P(v)-6$ to each vertex $v\in V(P)$ and $\mu(f)=2d(f)-6$ to each face $f\in F(P)$. Let $n,m,$ and $f$ denote the numbers of vertices, edges, and faces in $P$, respectively. Then, Euler's formula gives $\sum_{v\in V(P)}\mu(v)+\sum_{f\in F(P)}\mu(f)= (2m-6n)+(4m-6f)= -6(n-m+f)= -12$. Note that the initial charge of each vertex and each face of $P$ is non-negative except $5$-vertices of $P$. We apply the following discharging rule:
    \begin{enumerate}
        \item[\textbf{R1}] Each quadrilateral sends $1$ to each incident $5$-vertex.
    \end{enumerate}

    Since each $5$-vertex belongs to exactly one quadrilateral, so it receives $1$. Therefore, the final charge of $v$ is $d(v)-6+1=0$, for each $5$-vertex $v$ of $P$. Since the initial charge of each $6^+$-vertex is non-negative and they do not send any charge, each $6^+$-vertex ends up with non-negative final charge. Since each quadrilateral face $f$ is incident to at most two $5$-vertices, $f$ sends at most $2\cdot1$. Note that initial charge of each quadrilateral face is $2$. Consequently, each quadrilateral face ends up with non-negative final charge. Since the initial charge of each triangular face is $0$ and they do not send any charge, each triangular face ends up with non-negative final charge. Therefore, final charge of each vertex and face of $P$ is nonnegative. This is a contradiction the total initial charge $-12$. Hence, at least one quadrilateral is incident to at least three $5$-vertices.
\end{proof}

By Claim~\ref{sub_struct}, $P$ has a quadrilateral face $f$ that is incident to at least three $5$-vertices. Its corresponding kite in $H^+$ has at least three $6$-vertices. Since $f$ is a $4$-face and is incident to at least three $5$-vertices, $f$ is incident two adjacent $5$-vertices, say $x$ and $y$. Let $f=[x,y,a,b]$.Then, $d_{H^+}(x)=d_{H^+}(y)=6$. The corresponding kite in $H^+$ is a $K_4$, so $a$ and $b$ are common neighbors of $x,y$ in $H^+$. Since the edge $xy$ belongs to a cycle, the edge $xy$ not a bridge. Therefore, $xy$ is incident to two distinct faces in $P$. Let the other face incident to $xy$ be $f'$. Since quadrilateral faces are vertex-disjoint, $f'$ is not a quadrilateral. Consequently, $f'$ is a triangle. Let $f'=[x,y,z]$. Since the diagonal edges $xa$ and $yb$ are deleted in $P$, we have $z\ne a$ and $z\ne b$. Consequently, $a,b$, and $z$ are three distinct common neighbors of $x$ and $y$ in $H^+$.

Now, we show that $x$ and $y$ has three distinct common neighbors $a, b$ and $z$ in $H$. Since $H$ is a subgraph of $H^+$ and $\delta(H)\ge6$, we have $6\le d_H(x)\le d_{H^+}(x)=6$ and $6\le d_H(y)\le d_{H^+}(y)=6$. Consequently, no new edge incident to $x$ or $y$ was introduced while creating $H^+$ from $H$. Thus, $a,b,$ and $z$ are common neighbors of $x$ and $y$ in $H$. In particular, $d_H(x)=d_H(y)=6$ and $N_H(x)=N_{H^+}(x), \;N_H(y)=N_{H^+}(y)$.
\end{proof}

\subsection{Proof of Theorem~\ref{thm}}

Let $G$ be an IC-plane graph, and let $S=\{v\in V(G)~|~ d_G(v)>0 \text{ and } d_G(v) \text{ is even} \}$ be the set of positive even-degree vertices of $G$. We first select groups from $S$. Start with $U_1=S$. At step $i$, let $H_i=G[U_i]$.
\begin{enumerate}
\item If $H_i$ has a vertex $v_i$ of degree at most five, select $X_i=\{v_i\}$ and set $B_i=N_{H_i}(v_i)$.
\item Otherwise, $\delta(H_i)\ge6$. Select
$X_i=\{x_i,y_i\}$ where $x_iy_i\in E(H_i)$, $d_{H_i}(x_i)=d_{H_i}(y_i)=6$, and $r_i=|N_{H_i}(x_i)\cap N_{H_i}(y_i)|\ge3$. By Lemma~\ref{lem:structure_IC_planar}, such vertices $x_i$ and $y_i$ exist. Set $B_i=\bigl(N_{H_i}(x_i)\cup N_{H_i}(y_i)\bigr)\setminus\{x_i,y_i\}$.
\end{enumerate}

Then, set $U_{i+1}=U_i\setminus(X_i\cup B_i)$ and continue until no vertices remain.

\begin{claim}\label{noedge}
    There is no edge between vertices of $X_i$ and $X_j$ for any $i\ne j$.
\end{claim}
\begin{proof}
Without loss of generality, suppose that $i<j$.
At step $i$, we remove $X_i$ together with all its neighbors
that remain in $U_i$. Since $X_j\subseteq U_{i+1}$,
there is no edge between $X_i$ and $X_j$.
\end{proof}

Let $I$ be the union of $X_i$'s with $|X_i|=1$, and let $D$ be the union of $X_i$'s with $|X_i|=2$. Set
$R=V(G)\setminus(I\cup D)$. Thus, $G[I\cup D]$ is a disjoint union of isolated vertices and the selected edges. The batches $B_i$ partition
$S\setminus(I\cup D)$. A vertex of $B_i$ has a neighbor in $X_i$ and no neighbor in any earlier selected group $X_j$, for $j<i$. 
For each $v\in I$, choose an uncrossed incident edge $vf(v)$. Since $d_G(v)\ge2$ and at most one edge incident to $v$ is crossed, such an edge exists. Note that each neighbor of $v$ is in $R$. Consequently, $f(v)\in R$. We construct a graph $Q$ by deleting $D$ and contracting edge $vf(v)$ for each $v\in I$. These edges form a disjoint union
of stars, each containing exactly one vertex of $R$. Identify each contracted star by its center vertex in $R$. 
Note that we have contracted uncrossed edges. Thus no new crossing is introduced, and every edge retains at most its original crossing. Delete loops and parallel edges, if any.
Note that $Q$ is 1-planar, with vertex set $R$. Therefore, $Q$ admits a proper $6$-coloring by Theorem~\ref{thm:borodin}. Let $\varphi$ be a proper $6$-coloring of $Q$. We extend $\varphi$ to $G$. We color the groups $X_1, X_2, \ldots$ in reverse order.

\medskip
\noindent\textbf{Case 1:} $|X_i|=1$.
\medskip

Suppose $X_i=\{v_i\}$. For each $u\in B_i$, all vertices of $N_G(u)\setminus \{v_i\}$ are already colored. Thus, we need to ensure each vertex of $B_i$ sees an odd color in its neighborhood. Recall that $|B_i|\le5$. We color $v_i$ by avoiding odd color of each vertex of $B_i$. Thus, we avoid at most $5$ colors and we have $6$ available colors. So we can color $v_i$ while ensuring that each vertex of $B_i$ sees an odd color in its neighborhood.

\medskip
\noindent\textbf{Case 2:} $|X_i|=2$.
\medskip

Let $X_i=\{x,y\}$, and let $C=N_{H_i}(x)\cap N_{H_i}(y)$, $|C|=r$. Since $x,y$ are adjacent and $d_{H_i}(x)=d_{H_i}(y)=6$, we have $3\le r\le5$. Each of $x$ and $y$ has exactly $5-r$ private neighbors in $B_i$. Since there is no edge between $X_i$ and $X_j$ for any $i\ne j$ by Claim~\ref{noedge}, all neighbors of $x$ and $y$ outside $X_i$ are in $R$. We need to avoid odd color of private neighbor of $x$ at $x$. In addition, we need to avoid odd color of $y$ at $x$, since all of $N_G(y)\setminus\{x\}$ is already colored. Let $A$ be the list of colors available at $x$ after avoiding odd colors of each of its private neighbor and $y$. Then, $A$ has at least $6-\bigl((5-r)+1\bigr)=r$ colors. Similarly, $y$ has a list of available colors, after avoiding odd colors of each of its private neighbor and $x$ at $y$, $B$ containing at least $r$ colors. Let $A'\subseteq A$ and $B'\subseteq B$ be such that $|A'|=|B'|=r$. We will assign colors to $x$ and $y$ from $A'$ and $B'$. It remains to ensure existence of an odd color for each vertex in $C$. Fix $u\in C$.  Since $C\subseteq S$ and $|N_G(u)\setminus\{x,y\}|$ is even, the number of its already colored neighbors of $u$ is even. If each color appears an even of times in $N_G(u)\setminus\{x,y\}$, then we cannot assign same color to $x$ and $y$. Assigning distinct colors to $x$ and $y$ ensure existence of an odd color in $N_G(u)$. Therefore, such vertex forbids precisely the same color pairs. Note that there are at most $r$ number of same color pairs. Since $|N_G(u)\setminus\{x,y\}|$ is even, there exist even number of odd colors in $N_G(u)\setminus\{x,y\}$ whenever there exists an odd color in $N_G(u)\setminus\{x,y\}$. 

If exactly two colors, say $\alpha$ and $\beta$, occur an odd number of times, then we cannot assign pairs $(\alpha, \beta)$ and $(\beta, \alpha)$ to $x$ and $y$. All other pairs will ensure existence of an odd color in $N_G(u)$. Thus, $u$ forbids only
$(\alpha,\beta)$ and $(\beta,\alpha)$ pairs at $(x,y)$.

If at least four colors currently occur oddly, coloring two additional neighbors can change the parity of at most two colors. Therefore, there exists an odd color in $N_G(u)$ after coloring $x$ and $y$. Thus, $u$ does not forbid any pair.

\medskip

\noindent\textbf{Case 2.1:} $u$ sees an odd color in $N_G(u)\setminus\{x,y\}$, for each $u\in C$.

\medskip

Note that $C$ forbids at most $2r$ number of pair of colors at $(x,y)$. Recall that $(x,y)$ has $r^2$ choices. Since $r\ge3$, we have $2r<r^2$. Therefore, there is an available pair of colors for $x$ and $y$ that ensures existence of an odd color for each vertex in $B_i$, $x$, and $y$.

\medskip
\noindent\textbf{Case 2.2:} At least one vertex $u\in C$ does not have an odd color in $N_G(u)\setminus\{x,y\}$.

\medskip

Since there are at most $r$ number of same color pairs, $C$ forbids at most $r+2(r-1)=3\cdot r-2$ number of pair of colors at $(x,y)$. Recall that $(x,y)$ has $r^2$ choices. Since $r\ge3$, we have $3\cdot r-2<r^2$. Therefore, there is an available pair of colors for $x$ and $y$ that ensures existence of an odd color for each vertex in $B_i$, $x$, and $y$.

\medskip

Note that each vertex of $S\setminus(I\cup D)$ has a neighbor in $I\cup D$. Therefore, each vertex of $S\setminus(I\cup D)$ has an odd color after we finish coloring. Since each non-isolated vertex $v\in V(G)\setminus S$ has odd degree, $v$ has an odd color under every coloring. We ensure existence of an odd color for both vertices in $X_i$ whenever $|X_i|=2$ while coloring $X_i$. Therefore, each vertex of $D$ has an odd color. It remains to show that each vertex $v\in I$ has an odd color under $\varphi$. Fix a vertex $v\in I$. Recall that there is an edge $f(v)w$ in $Q$ corresponding to each edge $vw$ in $G$, for each $w\in N_G(v)\setminus\{f(v)\}$. Since we consider a proper $6$-coloring of $Q$, we have $c(f(v))\ne c(w)$ for any $w\in N(v)\setminus\{f(v)\}$. Since $v$ does not have any neighbor outside $R$, $f(v)$ occurs exactly once in $N_G(v)$. Therefore, $v$ has an odd color under $\varphi$.

\section*{Declarations}

\noindent{\bf Conflict of interest} The authors do not have any financial or non financial interests that are directly or indirectly related to the work submitted for publication.

\medskip

\noindent{\bf Data availability}
No data was used for the research described in this paper.

\medskip

	\section*{Declaration of generative AI and AI-assisted  technologies in the manuscript preparation process}
	
	During the preparation of this manuscript, the authors 
	used OpenAI to improve the language, readability, 
	and presentation of the manuscript. The authors carefully reviewed,  verified, and edited the generated content and take full responsibility for the accuracy and integrity of the published article.

\end{document}